\documentclass[11pt,a4paper]{article}
\usepackage[utf8]{inputenc}
\usepackage{amsmath,amssymb,amsthm,bm}
\usepackage[a4paper,margin=30mm]{geometry}
\usepackage{cite}
\AtBeginDocument{\lefthyphenmin=2\righthyphenmin=3}
\usepackage[hidelinks]{hyperref}
\hypersetup{pdftitle={k-Contact Partial Differential Equations},
  pdfauthor={Javier de Lucas}}
\newtheorem{theorem}{Theorem}
\newtheorem{proposition}{Proposition}
\newtheorem{corollary}{Corollary}
\theoremstyle{definition}
\newtheorem{definition}{Definition}
\newtheorem{example}{Example}

\newcommand{\PP}{\mathcal P}
\newcommand{\EE}{\mathcal E}
\newcommand{\dd}{\mathrm d}
\newcommand{\T}{\mathrm T}
\newcommand{\Levi}{\mathcal L_{\D}}
\newcommand{\C}{\mathcal C}
\newcommand{\R}{\mathbb R}
\def\D{\mathcal{D}}

\DeclareMathOperator{\rank}{rank}
\DeclareMathOperator{\spanop}{span}

\begin{document}
\title{$k$-Contact Partial Differential Equations}
\author{Javier de Lucas\\[3pt]
  \small Department of Mathematical Methods in Physics\\
  \small University of Warsaw, ul. Pasteura 5\\
  \small 02-093 Warszawa, Poland\\
  \small \href{mailto:javier.de.lucas@fuw.edu.pl}{javier.de.lucas@fuw.edu.pl}\\
  \small ORCID: \href{https://orcid.org/0000-0001-8643-144X}{0000-0001-8643-144X}}
\date{}
\maketitle

\begin{abstract}
Starting from the $k$-contact description of finite-order jet bundles, this work extends the study of partial differential equations to general polarised {\it k}-contact manifolds. Equations are treated as submanifolds and their solutions are locally given by polarised Legendrian submanifolds. This enables us to study prolongations, reductions, and reconstructions beyond jet geometry. This is particularly useful when jets are not
  natural, e.g. in techniques for differential equations not fixing a
  single jet framework, and simplifies the analysis of PDEs while
  generalising previous approaches. Examples based on lambda and
  telescopic symmetries, the heat equation, and other physical systems
  illustrate our procedures.
\end{abstract}



\section{Introduction}\label{sec:introduction}
Traditionally, a system of partial differential equations (PDEs) is represented by a submanifold $\mathcal{E}$ in a finite-order jet bundle $J^r\pi$, and its solutions are holonomic integral submanifolds of the Cartan distribution contained in $\mathcal{E}$ \cite{Olver1993}. Nevertheless, methods to analyse PDEs frequently require more general frameworks: infinite-dimensional manifolds \cite{Olver1993}, transformations changing the role of independent and dependent variables \cite{Olver1993,JetSource}, mixed jet manifolds \cite{JetSource}, or manifolds with extra variables \cite{Olver1993,JetSource}.  

$k$-contact geometry is a generalisation of contact geometry originally developed to study dissipative field theories \cite{Riv_23,GGM+_21}. The present work is a continuation of \cite{JetSource}, where finite-order jet bundles were characterised within polarised $k$-contact geometry via an intrinsic recognition theorem. That characterisation also suggests a broader theory of PDEs on polarised $k$-contact manifolds without imposing jet-type conditions. In this setting, a system of PDEs is a quadruple $(M,\D,\PP;\EE)$ with $(M,\D,\PP)$ being a polarised $k$-contact manifold and $\EE\subset M$ an equation submanifold. Its local solutions are polarised Legendrian submanifolds contained in $\EE$. This approach generalises techniques from contact geometry to study PDEs: Legendrian manifolds \cite{LRS_24}, Hamiltonian formalisms \cite{JetSource,LRS_24}, and Lie symmetries \cite{Riv_22}.

Building on the polarised Legendrian prolongation of \cite{JetSource}, we establish sufficient conditions for its iteration on polarised $k$-contact manifolds, recovering ordinary and mixed-order jet prolongations as particular cases. One of the main motivations is that the reduction of PDEs may produce geometric structures that are no longer jet bundles, even though their integral submanifolds still describe solutions of differential equations. We extend the projective reduction procedure of \cite{JetSource} from finite-order jets to polarised $k$-contact PDE systems whose reduced geometry need not be of jet type. The simultaneous reduction by compatible $\lambda$-symmetries provides another illustration of this procedure \cite{MurielRomero2012,JetSource}. Starting from the Hamiltonian-zero-locus construction of \cite{JetSource}, we establish a correspondence between invariant and reduced solutions via polarised Legendrian submanifolds in $\mathcal{E}$. Classical invariant-jet reduction is recovered under suitable regularity conditions.

We study a reduction theory via Lie symmetries transverse to the Cartan distribution that preserves the number of independent variables while lowering the contact corank, with local reconstruction from closed one-forms. Mixed-order systems, coverings, and the heat-to-Burgers transformation illustrate the framework beyond fixed jet presentations. 
Further examples illustrate the geometric treatment of exponential and telescopic non-local symmetries, and the integration of nonlinear ODEs through coverings. A similarity reduction of the heat equation illustrates the invariant-jet correspondence, complementing the transverse Reeb reduction leading to the Burgers equation.

Section~\ref{sec:kcontact} briefly recalls $k$-contact geometry and Section~\ref{sec:jets} applies this framework to finite-order jets.  Section~\ref{subsec:indefinite-prolongation} recalls polarised Legendrian prolongation and establishes sufficient conditions for its iteration to produce polarised $k$-contact manifolds at every finite order. Section~\ref{sec:systems} defines $k$-contact PDE systems and gives mixed-order and covering examples. Section~\ref{sec:symmetry-reduction} establishes the quotient criteria, and Section~\ref{subsec:geometric-quotient-systems} applies them to PDE systems and the two-$\lambda$ example. Section~\ref{subsec:general-cartan-orbit-reduction} treats invariant solutions under general Cartan symmetries, and Section~\ref{sec:reconstruction} gives the Levi criterion for local reconstruction. Section~\ref{sec:regular_lie_polarised_reduction} recovers classical Lie reduction, while Section~\ref{sec:transverse-reeb} develops transverse Reeb reduction and its heat-to-Burgers example. Section~\ref{sec:limits} summarises the work and provides an outlook.

\section{Distributional {\it k}-contact geometry}\label{sec:kcontact}
Let us recall basic definitions in $k$-contact geometry as well as its distributional approach~\cite{LRS_24}, and the conventions used for finite-order jet bundles in \cite{JetSource}. Unless otherwise stated, we work on open sets where all distributions under consideration, including their intersections, sums, projections and orbit distributions, have constant rank, and smooth local quotients exist.

Hereafter, $V$ stands for a real vector space of dimension $k\geq1$ with a basis given by $\{e_1,\ldots,e_k\}$. For $\bm\eta=\sum_{A=1}^k\eta^A\otimes e_A\in\Omega^1(U,V)$, one has $\ker\bm\eta:=\bigcap_{A=1}^k\ker\eta^A$ and\linebreak{} $\ker\dd\bm\eta:=\bigcap_{A=1}^k\ker\dd\eta^A$. Meanwhile, $\Gamma(\mathcal{D})$ is the space of sections taking values in a regular distribution $\mathcal{D}$ on $M$ and, in particular, $\mathfrak{X}(M):=\Gamma(\T M)$.   
\begin{definition}\label{def:kcontact-form}
A $V$-valued one-form $\bm\eta$ on $U\subset M$ is a \textit{$k$-contact form} if $\ker\bm\eta\neq 0$ has corank $k$ and $\T U=\ker\bm\eta\oplus\ker\dd\bm\eta$. The second summand is called \textit{Reeb distribution}. Moreover, $\D\subset\T M$ is a \textit{$k$-contact distribution} if every $x\in M$ admits a neighbourhood $U\ni x$ such that $\D|_U=\ker\bm\eta$ for a $k$-contact form $\bm \eta$ on $U$. Additionally, if $\bm \eta$ is defined on $M$, the pair $(M,\bm\eta)$ is a \textit{co-oriented $k$-contact manifold}.
\end{definition}
A one-contact manifold is a contact manifold.  Every $k$-contact form on $U$ admits a unique family of $k$-vector fields, $R_1,\ldots,R_k$, called the \textit{Reeb vector fields} of $\bm \eta$ so that $\iota_{R_\alpha}\eta^\beta=\delta_\alpha^\beta$ and $\iota_{R_\alpha}\dd\bm \eta=0$ for $\alpha,\beta=1,\ldots,k$. Let us describe $k$-contact distributions intrinsically  as follows. 

\begin{definition} The \textit{Levi form} of $\mathcal{D}$ is  the vector bundle morphism $\Levi:\Lambda^2\D\to\T M/\D$, with $\Levi(v,w):=[X,Y]_p \bmod\D_p$ for $\D$-valued extensions $X,Y$ of $v,w\in\D_p$. 
\end{definition}

The quotient $\T M/\mathcal{D}$ makes $\mathcal{L}_{\mathcal{D}}$ independent of the extensions $X,Y$. If $\ker \bm\eta=\D$ and $\overline{\bm\eta}:\T M/\D\to V$ is the induced isomorphism, then
\begin{equation}\label{eq:levi}
 \overline{\bm\eta}\bigl(\Levi(v,w)\bigr)=-\dd\bm\eta(v,w),\qquad \forall v,w\in \mathcal{D}_x,\qquad \forall x\in M.
\end{equation}
The distribution $\mathcal{D}$ is \textit{maximally non-integrable} if the kernel of $\mathcal{L}_\mathcal{D}$ is zero, namely  $\Levi(v,w)=0$ for every $w\in \mathcal{D}_x$ implies $v=0$. The \emph{Cauchy characteristic space} of a distribution $\D$ at $p\in M$ is 
\[
 \operatorname{Char}(\D)_p
 :=\{v\in\D_p:\Levi(v,w)=0,\forall w\in\D_p\}.
\]
If every $\operatorname{Char}(\D)_p$ has  constant dimension, they form the \emph{Cauchy characteristic distribution} of $\D$. Its local
sections are precisely the $X\in \Gamma(\D)$ satisfying $[X,\Gamma(\D)]\subset\Gamma(\D)$. A \textit{local Reeb frame} of $\mathcal{D}$ is a family of $k$ linearly independent commuting  Lie symmetries of $\mathcal{D}$ spanning a complement of $\mathcal{D}$ in $\T M$. A nonzero maximally non-integrable regular distribution need not be a $k$-contact distribution \cite{LRS_24,SF_25}.

\begin{theorem}\label{thm:distributional-characterisation}
A nonzero regular distribution $\mathcal{D}$ of corank $k$ is a $k$-contact distribution if and only if it is maximally non-integrable and $\mathcal{D}$ admits a local Reeb frame around every point.
\end{theorem}
The analysis of PDEs in finite-order jet manifolds via $k$-contact geometry is accomplished by means of a particular type of submanifolds to describe solutions and a certain class of vector fields to analyse their Lie symmetries. To study them, we will need the following definitions (see \cite{HLM_26,LLRS_25} for other applications).

\begin{definition} A \textit{$k$-contact vector field} relative to $(M,\mathcal{D})$ is a vector field $X$ on $M$ such that $[X,\Gamma(\mathcal{D})]\subset \Gamma(\mathcal{D})$.  If additionally $\mathcal{D}=\ker\bm\eta$ for a $k$-contact form $\bm\eta$ on $M$, then $X$ is called an \textit{$\bm\eta$-Hamiltonian vector field} and its associated \textit{$\bm\eta$-Hamiltonian $k$-function} is $\bm h_X:=-\iota_X\bm\eta=-\sum_{\alpha=1}^k\eta^\alpha(X)\otimes e_\alpha$.
\end{definition}

\begin{definition}\label{def:polarisation-prelim}
A subspace $L\subset\D_p$ is \textit{isotropic} if $\Levi|_{L\times_ML}=0$. It is \textit{Legendrian} if it is isotropic and admits an isotropic complement in $\D_p$. A \textit{polarisation} is an integrable Legendrian subbundle $\PP\subset\D$ of maximal rank among integrable Legendrian subbundles. In this case,  $(M,\mathcal{D},\mathcal{P})$ is called a \textit{polarised $k$-contact manifold}. A polarisation is \textit{split} if it admits, locally around each point, an integrable isotropic complement in $\D$. 
\end{definition}

$k$-Contact manifolds with $k>1,n\geq 1$ and dimension $nk+k+n$ have, at most, a unique polarisation of rank $nk$ \cite{LRS_24,JetSource}. Moreover, there are several results on the uniqueness of the polarisation for general types of $k$-contact distributions. Vector fields on $M$   leaving invariant $\mathcal{D}$ and $\mathcal{P}$ for a polarised $k$-contact manifold $(M,\mathcal{D},\mathcal{P})$ are called \textit{polarised vector fields}.

\begin{definition}
 A \textit{polarised Legendrian submanifold}  of $(M,\mathcal{D},\mathcal{P})$ is a submanifold $S\subset M$ that satisfies $\T S\subset\D$ and $\D|_S=\T S\oplus\PP|_S$.
\end{definition}

\section{Finite-order jets as polarised {\it k}-contact manifolds}\label{sec:jets}
Let us recall the approach to PDEs in finite-order jet manifolds devised in \cite{JetSource}. Let $\pi:E\to Q$ be a fibred manifold, with $\dim Q=n\geq1$, fibre dimension $m\geq1$, and $r\geq1$. Use multi-indices $I\in\mathbb N^n$, with $u^\alpha_I$ denoting partial derivatives with $\alpha=1,\ldots,m$ in terms of $x_1,\ldots,x_n$ a number of times $i_1,\ldots,i_n$, respectively. Let us write $\mathcal{C}^r_\pi$ for the Cartan distribution on the bundle $J^r\pi$ of jets of order $r$. Define $\pi_{r,s}:J^r\pi\rightarrow J^s\pi$ for $r>s$ to be the natural projection and $\mathcal G^r_\pi:=\ker\T\pi_{r,r-1}$. On each adapted coordinate system $(U,x^i,u^\alpha_I)$ to $J^r\pi$, the \textit{jet contact forms} satisfy
\begin{equation}\label{eq:contact}
 \theta^\alpha_I:=\dd u^\alpha_I-\sum_{j=1}^n u^\alpha_{I+e_j}\dd x^j,
 \,\, |I|\leq r-1,\,\, \alpha=1,\ldots,m,
 \,\, \mathcal{C}^r_\pi=\!\!\!\bigcap_{\alpha=1,\ldots,m,|I|<r}\ker\theta^\alpha_I.
\end{equation}
The corank of $\mathcal{C}^r_\pi$ is $N^r_\pi:=m\binom{n+r-1}{r-1}$ while $I+e_j=(i_1,\ldots,i_j+1,\ldots,i_n)$. The \textit{truncated total derivatives} $D_i=\partial_{x^i}+\sum_{\alpha,|I|<r}u^\alpha_{I+e_i}\partial_{u^\alpha_I}$
and the vector fields $\partial_{u^\alpha_K}$, with $|K|=r$, span $\mathcal C^r_\pi$.  The distribution $\mathcal{G}^r_\pi$ is integrable, isotropic, has rank $m\binom{n+r-1}{r}$, and $\rank(\mathcal{C}^r_\pi/\mathcal{G}^r_\pi)=n$. It can be proved that its rank is maximal among all isotropic subbundles of $\mathcal{C}^r_\pi$. Write $x^I=x_1^{i_1}\ldots x_n^{i_n}$ and $(J-I)!=(j_1-i_1)!\ldots(j_n-i_n)!$.

The following theorem was proved in \cite{JetSource} and is recalled here for subsequent use.

\begin{theorem}\label{thm:jets-kcontact}
Each $\mathcal{C}^r_\pi$ is an $N^r_\pi$-contact distribution. In particular, it is maximally non-integrable and, in  $(U,x^i,u^\alpha_J)$, admits a Reeb frame 
\begin{equation}\label{eq:jet-reeb}
 R^J_\alpha=\sum_{I\leq J}\frac{x^{J-I}}{(J-I)!}\partial_{u^\alpha_I},
 \qquad |J|\leq r-1,\quad \alpha=1,\ldots,m.
\end{equation}
In particular, $\T U=\C^r_\pi|_U\oplus\spanop\{R^J_\alpha\}$. The associated $N^r_\pi$-contact form is
\begin{equation}
\bm\eta^r_\pi=\sum_{\alpha=1}^m\sum_{|J|\le r-1}\eta^\alpha_J\otimes e^J_\alpha,\,\,
\eta^\beta_J=\sum_{\substack{L\ge J\\|L|\le r-1}}(-1)^{|L-J|}\frac{x^{L-J}}{(L-J)!}\theta^\beta_L,\,\,\beta=1,\ldots,m.
\end{equation}
\end{theorem}

The $\bm\eta^r_\pi$ is locally defined and depends on the adapted coordinates; but $\mathcal{C}^r_\pi$ is canonical.  The components of $\bm\eta^1_\pi$ are the standard jet contact forms, but this is not the case for $r>1$. This is why it is difficult to state that Cartan distributions for $r>1$ are $N^r_\pi$-contact distributions \cite{JetSource}. 

\textit{Cartan symmetries} on $J^r\pi$ are vector fields on $J^r\pi$ that are Lie symmetries of $\mathcal{C}^r_\pi$. This is the same as being an $N^r_\pi$-contact vector field. Cartan symmetries admit local $k$-Hamiltonian functions induced by $\bm\eta^r_\pi$. Let $\EE\subset J^r\pi$ be a submanifold. The solutions of $\mathcal{E}$ are locally polarised Legendrian submanifolds of $(J^r\pi,\mathcal{C}^r_\pi,\mathcal{G}^r_\pi)$ contained in $\mathcal{E}$.  Indeed, $\mathcal{C}^r_\pi\cap\ker\T\pi_r=\mathcal G^r_\pi$, so $\pi_r|_S:S\subset J^r\pi\rightarrow Q$ is a local diffeomorphism. Write $S$ as a graph over $Q$. Pulling back \eqref{eq:contact} gives $\partial_i u^\alpha_I=u^\alpha_{I+e_i}$ for $|I|<r$; induction identifies the graph with $j^r\phi$ for a local section $\phi$ of $\pi$. Conversely a jet graph satisfies these relations and the complementarity condition. Along such a solution, $\C^r_\pi=\T S\oplus\mathcal{G}^r_\pi$ at  $S$. 

The $\mathcal{G}^r_\pi$ has a canonical role as a polarisation. Indeed, the maximal-rank property in Definition~\ref{def:polarisation-prelim} was proved in \cite{JetSource}. The  complement $H^r_\pi=\spanop\{D_i\}$ induced on each adapted chart to $J^r\pi$ is integrable and isotropic. Hence, $\mathcal{G}^r_\pi$ is Legendrian and a split polarisation. There are several ways to determine $\mathcal{G}^r_\pi$ from $\mathcal{C}^r_\pi$ which allow one to ensure that Cartan symmetries are Lie symmetries of $\mathcal{G}^r_\pi$ for many cases (see \cite[p. 594]{Shibuya2009} or \cite{JetSource,LRS_24,Yamaguchi1983}). \textit{Polarised Cartan symmetries} are Cartan symmetries for $\mathcal{C}^r_\pi$ that leave invariant $\mathcal{G}^r_\pi$ too. 

\section{{\it k}-contact prolongations of polarised {\it k}-contact manifolds}
\label{subsec:indefinite-prolongation}

Let us recall the polarised Legendrian prolongation introduced in \cite{JetSource}, which recovers the passage from $J^r\pi$ to $J^{r+1}\pi$. We here establish sufficient conditions for iterating this construction beyond the jet-type setting while retaining a polarised $k$-contact manifold at every stage.

Consider $(M,\D,\PP)$, set $n=\rank(\D/\PP)$, and define
\[
M^{(1)}:=\operatorname{Leg}_{\PP}(\D)
=\{(x,\Lambda):\D_x=\Lambda\oplus\PP_x,\ 
(\Levi)_x(\Lambda,\Lambda)=0\}.
\]
Assume that $M^{(1)}$ is a fibre bundle over $M$ with projection $\rho:M^{(1)}\to M$. Define
\[
\D^{(1)}_{(x,\Lambda)}
:=\{W\in\T_{(x,\Lambda)}M^{(1)}:
\T\rho(W)\in\Lambda\},
\qquad
\PP^{(1)}:=\ker\T\rho.
\]

\begin{proposition}
\label{prop:legendrian-vertical-prolongation}
The Gauss lift of every polarised Legendrian submanifold $S\subset M$, namely \(
S^{(1)}:=\{(x,\T_xS):x\in S\}, \) is an integral submanifold of $\D^{(1)}$ complementary to $\PP^{(1)}$. In particular, it is polarised Legendrian whenever $(M^{(1)},\D^{(1)},\PP^{(1)})$ is polarised $k'$-contact.
\end{proposition}

\begin{proof}
Every vertical vector takes values in $\D^{(1)}$, and brackets of vertical vector fields remain vertical. Hence, $\PP^{(1)}$ is involutive and isotropic. Since $\D^{(1)}/\PP^{(1)}$ is naturally identified with $\Lambda$, its rank is $n$. Moreover, $\dim M^{(1)}=\dim M+\rank\PP^{(1)}$ and $\rank\D^{(1)}=n+\rank\PP^{(1)}$. As $\rank\D=n+\rank\PP$ and $\operatorname{corank}\D=k$, we obtain
\[
\operatorname{corank}\D^{(1)}=\dim M-n=k+\rank\PP.
\]
On the Gauss lift, $\T\rho$ identifies $\T S^{(1)}$ with $\T S=\Lambda$. Hence, $\T S^{(1)}\subset\D^{(1)}$ and $\D^{(1)}|_{S^{(1)}}=\T S^{(1)}\oplus\PP^{(1)}|_{S^{(1)}}$, proving the claim.
\end{proof}

For ordinary jet bundles, $M^{(1)}$ can be identified with $J^{r+1}\pi$, while $\D^{(1)}$ is identified with $\C^{r+1}_\pi$ and $\PP^{(1)}$ with $\ker\T\pi_{r+1,r}$ (see \cite{JetSource}). For a general $(M,\D,\PP)$, the triple $(M^{(1)},\D^{(1)},\PP^{(1)})$ need not be $k'$-contact. When it is, we call it the \textit{$k$-contact prolongation of $(M,\D,\PP)$}. Let us give sufficient conditions for the existence of iterated $k$-contact prolongations, recovering prolongations of  ordinary and mixed-order jet spaces as particular cases.

Let $H=\mathbb R^n$ and $V\subset F$ be finite-dimensional real vector spaces, and let $\operatorname{End}(F)$ be the space of endomorphisms of $F$. Let $C_1,\ldots,C_n\in\operatorname{End}(F)$ commute. On $M_0=U\times F$, where $U\subset H$ is open, set
\[
D_i:=\partial_{x^i}+(C_i z)^{\mathrm{vert}},\qquad
\D_0:=\operatorname{span}\{D_1,\ldots,D_n\}\oplus V^{\mathrm{vert}},\qquad
\PP_0:=V^{\mathrm{vert}},
\]
where $a^{\mathrm{vert}}$ is the constant vertical field on $M_0$ associated with $a\in F$ relative to the projection $M_0\to U$.

For $J^r\pi$ and $r\ge1$, take $F=\bigoplus_{j=0}^r S^jH^*\otimes E$, $V=S^rH^*\otimes E$, with $C_i$ the symmetric contractions \cite{JetSource}. The hypotheses of the following theorem hold with $a_i:=(e^i)^{\otimes r}\otimes v$ for any fixed $v\ne0$, and $V_q:=S^{r+q}H^*\otimes E$. Direct sums with different orders recover mixed-order jets.

\begin{theorem}\label{thm:indefinite-polarised-prolongation}
Suppose that $V\cap(C_1V+\ldots+C_nV)=0$, $\bigcap_i\ker(C_i|_V)=0$, and some basis $(e_i)$ of $H$ admits vectors $a_i\in V$ with $C_j a_i=0$ for $j\ne i$ and $C_i a_i\ne0$. Then $(M_0,\D_0,\PP_0)$ is polarised $k_0$-contact, with $k_0=\dim F-\dim V$, and admits non-empty regular polarised $k_q$-contact prolongations of every finite order, where $k_q=\dim F_q-\dim V_q$, $\rank(\D_q/\PP_q)=n$, and $k_{q+1}=\dim F_q$.
\end{theorem}

\begin{proof}
Put $F_0=F$, $V_0=V$, $C_i^{(0)}=C_i$, and define recursively
\[
\begin{aligned}
V_{q+1}&=\{A\in H^*\otimes V_q:C_i^{(q)}A(e_j)=C_j^{(q)}A(e_i)\},\\
F_{q+1}&=F_q\oplus V_{q+1},\\
C_i^{(q+1)}(z,A)&=(C_i^{(q)}z+A(e_i),0).
\end{aligned}
\]
The $C_i^{(q)}$ commute by induction. At $q=0$, one has $V_q\cap(C_1^{(q)}V_q+\ldots+C_n^{(q)}V_q)=0$ by assumption; for $q\ge1$, it follows from $C_i^{(q)}V_q\subset F_{q-1}$ and $F_q=F_{q-1}\oplus V_q$. Thus, isotropic complements to $\PP_q$ are precisely graphs of elements of $V_{q+1}$, giving $M_q=U\times F_q$ and
\[
\D_q=\operatorname{span}\{\partial_{x^i}+(C_i^{(q)}z)^{\mathrm{vert}}\}\oplus V_q^{\mathrm{vert}},\qquad
\PP_q=V_q^{\mathrm{vert}}.
\]
Up to sign, the Levi tensor has only mixed pairings $b_q(h,a)=C_h^{(q)}a\bmod V_q$, where $C_h^{(q)}=h^1C_1^{(q)}+\ldots+h^nC_n^{(q)}$. Its vertical radical is trivial at $q=0$ by assumption and at $q\ge1$ because $V_q\subset H^*\otimes V_{q-1}$.

Let $(e^i)$ be dual to $(e_i)$. The nonzero tensors $a_i^{(q)}=(e^i)^{\otimes q}\otimes a_i$ belong to $V_q$ for all $q$, and
\[
b_0(h,a_i)=e^i(h)C_i a_i\bmod V,\qquad
b_q(h,a_i^{(q)})=e^i(h)a_i^{(q-1)}\bmod V_q\quad(q\ge1).
\]
Hence, the horizontal Levi radical also vanishes. More generally, for an $\ell$-plane $A\subset H$, choose $\ell$ of the $e^i$ whose restrictions to $A$ are independent. The corresponding mixed Levi maps on $A$ are independent, so $V_q\to\operatorname{Hom}(A,F_q/V_q)$ has rank at least $\ell$. Every isotropic subspace projecting onto $A$ therefore has dimension at most $\ell+\dim V_q-\ell=\dim V_q$. Thus, $\PP_q$ has maximal isotropic rank; it is integrable, with the commuting horizontal fields as an isotropic complement.

Finally, for $x_0\in U$, the vertical fields
\[
R_a^{(q)}=\left(\exp\left[\sum_i(x^i-x_0^i)C_i^{(q)}\right]a\right)^{\mathrm{vert}},
\]
with $a$ ranging over a complement of $V_q$ in $F_q$, form locally a commuting transverse frame preserving $\D_q$. Theorem \ref{thm:distributional-characterisation} completes the proof.
\end{proof}

\section{Geometric systems on polarised {
\it k}-contact manifolds}\label{sec:systems}
Based on the description of PDEs in $J^r\pi$ via polarised Legendrian submanifolds in \cite{JetSource}, we extend the notion of a PDE system to general polarised $k$-contact manifolds.

\begin{definition}\label{def:geometric-system}
A \emph{$k$-contact PDE} is a quadruple $(M,\D,\PP;\EE)$, where $(M,\D,\PP)$ is a polarised $k$-contact manifold and $\EE\subset M$ is  a submanifold. A \emph{local solution} of $(M,\D,\PP;\EE)$ is a polarised Legendrian  submanifold $S\subset\EE$. A \textit{Cartan symmetry} of $(M,\mathcal{D},\mathcal{P};\mathcal{E})$ is a $k$-contact vector field tangent to $\mathcal{E}$. 
\end{definition}

A system of PDEs  in $J^r\pi$ is  a special case of
Definition~\ref{def:geometric-system}.  We have that $(J^r\pi,\C^r_\pi,\mathcal G^r_\pi)$  is a polarised $N^r_\pi$-contact manifold \cite{JetSource}. Thus, $(J^r\pi,\C^r_\pi,\mathcal G^r_\pi;\EE)$ is a
$k$-contact PDE system. Its polarised Legendrian solutions are
locally precisely the images of the jet prolongations $j^r s$ of
local sections $s$ of $\pi$ satisfying $j^r s(x)\in\EE$ throughout
their domain. 

Let us now consider an example in \cite{JetSource} in this new light. Our goal is to see that manifolds that naturally appear in certain techniques for PDEs that do not fit into a single jet bundle, can be studied as $k$-contact PDEs.

Let $\pi:E\to Q$ and $\pi':E'\to Q$ have fibre dimensions $m$ and $m'$, and take $p,q\geq1$. Set a mixed jet manifold $Z:=J^p\pi\times_Q J^q\pi'$ and
\begin{equation}\label{eq:mixed-jets}
 \begin{gathered}
  \D_Z:=(\T\rho)^{-1}(\C^p_\pi)\cap
       (\T\rho')^{-1}(\C^q_{\pi'}),\quad
  \PP_Z:=\ker\T(\pi_{p,p-1}\times_Q\pi'_{q,q-1}),
 \end{gathered}
\end{equation}
where $\rho,\rho'$ denote the projections to the factors. The natural distribution is $N$-contact, with
\[
 N=m\binom{n+p-1}{p-1}+m'\binom{n+q-1}{q-1},
\]
and $\PP_Z$ is its canonical polarisation. 
Let us use a  submanifold $\EE\subset Z$ to encode a PDE in a manifold which only admits derivatives of the two fields at orders $p$ and $q$, without raising both to a common jet order, as normally done for studying PDEs with jet bundles. The characterisation of polarised Legendrian submanifolds in \cite{JetSource} says precisely that an integral submanifold $S\subset Z$ of $\mathcal{D}_Z$ is a polarised Legendrian solution if and only if 
\begin{equation}\label{eq:mixed-holonomic-solutions}
 S=\operatorname{im}(j^p\sigma,j^q\sigma')
\end{equation}
locally, for sections $\sigma$ and $\sigma'$ of the two fibrations, respectively. Thus, the solutions of $\mathcal{E}$ are locally of the form
$(j^p\sigma,j^q\sigma')(U)\subset\EE$ for some $U\subset Q$.
\begin{example}
Let us consider a coupled system which shows how to avoid considering  $J^2(Q,\mathbb{R}^2)$. Take $Q=\mathbb R^2$ with coordinates $(t,x)$, projections $(t,x,u)\stackrel{\pi}{\mapsto} (t,x)$ and $(t,x,v)\stackrel{\pi'}{\rightarrow} (t,x)$, while $Z=J^2(Q,\mathbb R)_u\times_Q J^1(Q,\mathbb R)_v$ and
\[
 \mathcal{P}_Z=\ker \T(\pi_{2,1}\times_ Q\pi'_{1,0}),\qquad
 \EE=\{u_t-v=0,\ v_t-u_{xx}=0\}\subset Z.
\]
In view of \eqref{eq:mixed-holonomic-solutions}, the polarised Legendrian solutions of $\EE$ are precisely the pairs $(j^2u,j^1v)$ with $v=u_t$ and $v_t=u_{xx}$. Note that $Z^{(1)}=J^3(Q,\mathbb{R})\times_QJ^2(Q,\mathbb{R})$. 
\end{example}
\begin{example}\label{ex:burgers-covering}
Let us detail an alternative expression of the Burgers equation (see \cite{CatalanoFerraioli2007,CFGaeta2020,MurielRomero2012} for other alternative approaches) as Legendrian polarised submanifolds. Consider the Burgers equation $u_t=u_{xx}+2uu_x$ and introduce a potential $w$ by
\begin{equation}\label{eq:burgers-potential-system}
 w_x=u,\qquad w_t=u_x+u^2.
\end{equation}
The compatibility condition $w_{xt}=w_{tx}$ is precisely the Burgers equation. Conversely, along any smooth Burgers solution, $u\,\dd x+(u_x+u^2)\,\dd t$ is closed and admits a local potential $w$ determined up to an additive constant.

Let $M=J^1(\mathbb R^2,\mathbb R^2)$, with independent variables $(x,t)$, dependent variables $(u,w)$ and jet coordinates
$(p,q,a,b)=(u_x,u_t,w_x,w_t)$. Its canonical  two-contact form and polarisation are given by
\[
 \bm\eta=(\dd u-p\,\dd x-q\,\dd t,\,
          \dd w-a\,\dd x-b\,\dd t),\,\,
 \D=\ker\bm\eta,\,\,
 \PP=\spanop\{\partial_p,\partial_q,\partial_a,\partial_b\}.
\]
The Reeb fields of $\bm\eta$ are $\partial_u$ and $\partial_w$. The equation 
$\widetilde\EE=\{a-u=0,\ b-p-u^2=0\}$ defines a two-contact PDE system $(M,\D,\PP;\widetilde\EE)$. Its polarised Legendrian solutions are precisely the first jets of pairs $(u,w)$ satisfying \eqref{eq:burgers-potential-system}.

Although $\widetilde{\EE}$ is defined by first-order equations, the existence of polarised Legendrian integral surfaces requires the compatibility condition $w_{xt}=w_{tx}$, which is precisely the second-order Burgers equation. Conversely, every local solution of Burgers determines such an integral surface, uniquely up to an additive constant in $w$.

\end{example}

\section{Reduction of polarised {\it k}-contact
distributions}\label{sec:symmetry-reduction}

This section devises a reduction and reconstruction for $k$-contact PDE systems $(M,\D,\PP;\EE)$ by Lie symmetries preserving $\mathcal{D}, \mathcal{P}$ and the equation submanifold $\mathcal{E}$. In particular, one has to examine the induced Levi tensor and the conditions under which integral manifolds of the reduced distribution can be lifted to solutions of the original equation. The reduction and jet-recognition constructions of \cite{JetSource} serve as our starting point. Here the quotient is studied as a polarised $k$-contact manifold without requiring a jet-type polarisation.

Let $(M,\mathcal D,\mathcal P;\mathcal E)$ be a polarised PDE system. Assume that a Lie group $G$ acts on $M$ by diffeomorphisms preserving $\mathcal D$, $\mathcal P$, and $\mathcal E$. Let $\mathcal D^G$ denote the distribution tangent to the group orbits. As standard in this work, we assume an open set $U\subset M$ where the action admits a quotient $q:U\to B=U/G$. 

\begin{proposition}
\label{prop:projected-polarised-distributions}
Let $(M,\mathcal D,\mathcal P)$ be a polarised $k$-contact manifold, and let a Lie group $G$ act locally by diffeomorphisms preserving $\mathcal D$ and $\mathcal P$. Suppose that  $q:U\to B=U/G$ is a submersion. Then, both enlarged distributions are projectable and induce regular distributions on $B$ given by
\begin{equation}\label{eq:reduced-distributions}
 \overline{\mathcal D}
 :=Tq(\mathcal D+\mathcal D^G),\qquad
 \overline{\mathcal P}
 :=Tq(\mathcal P+\mathcal D^G).
\end{equation}
Moreover, $\overline{\mathcal P}\subset\overline{\mathcal D}$ is involutive and isotropic with respect to  $\mathcal{L}_{\overline{\mathcal D}}$.
\end{proposition}

\begin{proof}
Since the action of $G$ preserves $\mathcal D$, $\mathcal P$ and the orbit distribution $\mathcal D^G$, it preserves both enlarged distributions. Their constant ranks and the smooth quotient imply projectability. Since $\mathcal P$ is involutive and the infinitesimal generators preserve $\mathcal P$, the enlarged distribution $\mathcal P+\mathcal D^G$ is involutive. Its image $\overline{\mathcal P}$ is therefore involutive. As $\overline{\mathcal P}\subset\overline{\mathcal D}$, the Levi tensor of $\overline{\mathcal D}$ vanishes on $\overline{\mathcal P}\times\overline{\mathcal P}$, establishing isotropy.
\end{proof}

It is not automatic that  $(B,\overline{\D},\overline{\PP})$ is a polarised $k'$-contact manifold: this has to be verified separately . For $r\ge2$, or $r=1$ with fibre dimension $m>1$, the canonical jet polarisation is determined by the Cartan distribution (Section~\ref{sec:jets} and \cite{JetSource}). Hence, an action preserving $\mathcal C^r_\pi$ also preserves $\mathcal G^r_\pi$, giving the following corollary.

\begin{corollary}\label{cor:jet-cartan-automatically-polarised}
Let a local Lie group act on $J^r\pi$, with $r\ge2$ or $r=1$ and $m>1$, preserving $\C^r_\pi$ and an equation submanifold $\EE$. Then, it also preserves $\mathcal G^r_\pi$. Consequently, both projected distributions in \eqref{eq:reduced-distributions} are well defined on the regular quotient locus without an additional polarisation-invariance hypothesis.
\end{corollary}

For general polarised $k$-contact manifolds, or for ordinary contact ($k=1$), preservation of the chosen polarisation may fail. 

Let us determine what remains of the non-integrability
of the original distribution.  The mapping $Tq$ induces a
surjective linear map
\[
 \beta_p:T_pM/\mathcal D_p
 \longrightarrow
 T_{q(p)}B/\overline{\mathcal D}_{q(p)},\qquad \forall p\in M,
\]
whose kernel is
$(\mathcal D_p+\mathcal D^G_p)/\mathcal D_p$.

\begin{proposition}\label{prop:reduced-Levi} Define
$
 \mathcal R_p:=
 \left\{
 v\in\mathcal D_p:
 \mathcal L_{\mathcal D}(v,\mathcal D_p)
 \subset\ker\beta_p
 \right\}.
$
For every $v,w\in\mathcal D_p$, one has that
\begin{equation}\label{eq:Levi-under-reduction}
 \mathcal L_{\overline{\mathcal D}}
       (T_pq(v),T_pq(w))
 =
 \beta_p\bigl(\mathcal L_{\mathcal D}(v,w)\bigr),\quad  \operatorname{ker}
 \mathcal L_{\overline{\mathcal D},q(p)}
 \simeq
 \mathcal R_p/(\mathcal D_p\cap\mathcal D^G_p).
\end{equation}
In particular,  $\overline{\mathcal{D}}$ is maximally non-integrable if and only if
$\mathcal R_p=\mathcal D_p\cap\mathcal D^G_p$.
\end{proposition}

\begin{proof}
Choose local vector fields $V,W$ taking values in
$\mathcal D$, projecting to vector fields on $B$, and
satisfying $V_p=v$ and $W_p=w$. Such fields exist locally
because $\mathcal D$ is invariant and projects onto
$\overline{\mathcal D}$, while distributions are assumed to be regular. Then, the behaviour of the Lie bracket
under a submersion gives
$Tq([V,W])=[Tq(V),Tq(W)]$.
Taking classes modulo the corresponding distributions
proves the first part of \eqref{eq:Levi-under-reduction}. Next, a vector $Tq(v)\in\overline{\mathcal D}_{q(p)}$ belongs
to the radical of the reduced Levi tensor exactly when
$\beta_p(\mathcal L_{\mathcal D}(v,w))=0$ for every
$w\in\mathcal D_p$. Then,
$\ker Tq|_{\mathcal D_p}=\mathcal D_p\cap\mathcal D^G_p$, which finishes the proof.
\end{proof}

The reduced Levi condition is necessary but, for $k'>1$, the existence of a local Reeb frame must also be verified. The latter can be tested before taking the quotient, without assuming that the action is a prolongation.

\begin{proposition}
\label{prop:reduced-reeb-criterion}
Under the regular quotient hypotheses above, set $\mathcal A=\D+\mathcal D^G$ and suppose $k'=\operatorname{corank}\overline{\D}>0$. The reduced distribution $\overline{\D}$ is $k'$-contact if and only if $ \overline{\D}\neq 0$, 
\(
 \mathcal R_p=\D_p\cap\mathcal D^G_p
\)
and, locally, there are $k'$ vector fields $Y_a$ satisfying
\begin{equation}\label{eq:reeb-normaliser-conditions}
 \begin{gathered}
 \relax [Y_a,\Gamma(\mathcal D^G)]\subset\Gamma(\mathcal D^G),\qquad
 [Y_a,\Gamma(\mathcal A)]\subset\Gamma(\mathcal A),\\
 [Y_a,Y_b]\in\Gamma(\mathcal D^G),\qquad
 TM=\mathcal A+\operatorname{span}\{Y_1,\ldots,Y_{k'}\}.
 \end{gathered}
\end{equation}
\end{proposition}
\begin{proof}
The first condition in \eqref{eq:reeb-normaliser-conditions} makes the $Y_a$ projectable; the second makes their projections symmetries of $\overline{\D}$. The remaining conditions say that these projected symmetries commute and form a complement to $\overline{\D}$. The Levi-radical criterion of Proposition~\ref{prop:reduced-Levi} and the distributional characterisation in Theorem~\ref{thm:distributional-characterisation} now imply that $\overline{\D}$ is $k'$-contact. Conversely, a local Reeb frame of $\overline{\D}$ has local projectable lifts satisfying \eqref{eq:reeb-normaliser-conditions}, and $k'$-contact nondegeneracy implies the stated condition on $\mathcal R_p$.
\end{proof}

\begin{corollary} 
\label{cor:strict-action-reeb-descent}
Suppose, in addition, that the action preserves a local adapted $k$-contact form $\bm\eta$. If the reduced Levi tensor has trivial radical, $k'>0$ and $\overline{\D}\neq 0$, then $\overline{\D}$ is $k'$-contact.
\end{corollary}
\begin{proof}
By uniqueness of the Reeb frame of $\bm\eta$, every Reeb field is invariant under the strict action and hence projectable. The projected fields commute, preserve $\overline{\D}$, and span $TB/\overline{\D}$ because the original Reeb fields complement $\D$. Selecting $k'$ projected fields whose classes are locally independent gives a local Reeb frame of the quotient. The preceding proposition applies.
\end{proof}

When $k'=1$ and $\overline{\D}\neq 0$, triviality of the reduced Levi radical alone already implies ordinary contactness. In every case, maximality of the descended polarisation remains a separate requirement for obtaining a polarised PDE system.

\begin{example} 
Consider $M=J^1(\mathbb R,\mathbb R)\times\mathbb R_w$
with coordinates $(x,u,p,w)$ and the covering
$w_x=p^2$, where $p=u_x$. The distributions
\[
 \D=\ker(du-p\,dx,dw-p^2\,dx),\qquad
 \PP=\spanop\{\partial_p\}
\]
define a polarised two-contact manifold. Indeed, $\partial_u,\partial_w$ form a commuting Reeb frame,
and the Levi pairing of $\partial_p$ with $\partial_x+p\partial_u+p^2\partial_w$ is represented by $\partial_u+2p\partial_w$.

Reduction by the symmetry $\partial_u$ gives
\[
 \overline\D=\ker(dw-p^2\,dx),\qquad
 \overline\PP=\spanop\{\partial_p\}.
\]
The reduced distribution is contact precisely on
$p\ne0$, since
\[
 (dw-p^2\,dx)\wedge d(dw-p^2\,dx)
 =-2p\,dw\wedge dp\wedge dx.
\]
Thus, even a strict symmetry quotient of a polarised
$k$-contact manifold may lose contact nondegeneracy
on a hypersurface. This explicitly illustrates Proposition~\ref{prop:reduced-Levi}. Its integral
curves satisfy $w_x=p^2$, and the original solutions are locally reconstructed by integrating $u_x=p$.

\end{example}

\section{Reduction  of {\it k}-contact PDEs}\label{subsec:geometric-quotient-systems}

Let us extend the projective reduction conditions of \cite{JetSource} for finite-order jets to general polarised $k$-contact manifolds. Let $\mathcal D^G$ be a regular integrable distribution with local quotient $q:U\to B$. Instead of requiring its flows to preserve $\D$ and $\PP$, let us require
\begin{equation}\label{eq:projective-polarised-reduction}
 [\Gamma(\mathcal D^G),\Gamma(\D+\mathcal D^G)]
 \subset\Gamma(\D+\mathcal D^G),\,\,
 [\Gamma(\mathcal D^G),\Gamma(\PP+\mathcal D^G)]
 \subset\Gamma(\PP+\mathcal D^G).
\end{equation}
The second condition does not follow from the first for an arbitrary $k$-contact distribution. In the jet cases of Corollary~\ref{cor:jet-cartan-automatically-polarised}, preservation of $\mathcal C^r_\pi$ itself implies preservation of $\mathcal G^r_\pi$. However, invariance of $\mathcal C^r_\pi+\mathcal D^G$ alone does not imply the second condition in \eqref{eq:projective-polarised-reduction}; it must be checked separately.

\begin{theorem} \label{thm:polarised-geometric-system-reduction}
Let $(M,\D,\PP;\EE)$ be a polarised PDE, and let $q:U\to B$ be a local quotient with $\ker Tq=\mathcal D^G$ satisfying \eqref{eq:projective-polarised-reduction}. Let $N\subset U$ be an embedded submanifold and put $\EE_N:=\EE\cap N$. Assume:
\begin{enumerate}
\item $\EE_N$, $N'=q(N)$, and $\EE'=q(\EE_N)\subset N'$ are embedded submanifolds, and the restrictions of $q$ to $N$ and $\EE_N$ are submersions onto their respective images.
\item Along $N$, the distributions
\[
 A_D=(TN+\mathcal D^G)\cap(\D+\mathcal D^G),\qquad
 A_P=(TN+\mathcal D^G)\cap(\PP+\mathcal D^G)
\]
are projectable through $q|_N$.
\end{enumerate}
Then, the distributions
\begin{equation}\label{eq:modular-reduced-triple}
 \D'=Tq(A_D),\qquad
 \PP'=Tq(A_P)
\end{equation}
are well defined on $N'$, with $\PP'\subset\D'$. Moreover, the induced distributions of the reduced equation satisfy
\begin{equation}\label{eq:reduced-equation-distributions}
 \begin{aligned}
 T\EE'\cap\D'&=Tq\big((T\EE_N+\mathcal D^G)\cap(\D+\mathcal D^G)\big),\\
 T\EE'\cap\PP'&=Tq\big((T\EE_N+\mathcal D^G)\cap(\PP+\mathcal D^G)\big).
 \end{aligned}
\end{equation}
If $(N',\D',\PP')$ is a polarised $k'$-contact manifold, then
$(N',\D',\PP';\EE')$ is a reduced polarised PDE system.

If $S\subset\EE_N$ is a polarised Legendrian solution with $\mathcal D^G|_S\subset TS$, its regular local image $S'=q(S)$ is a polarised Legendrian solution of the reduced system. If, in addition, $(N',\D',\PP')$ satisfies the jet-type recognition hypotheses of \cite{JetSource}, the reduced ambient geometry is locally a finite-order jet bundle and $\EE'$ represents a reduced system of PDEs in that bundle.
\end{theorem}

\begin{proof}
The projectability and constant-rank hypotheses yield the smooth distributions \eqref{eq:modular-reduced-triple}. Because $\mathcal D^G$ is contained in both enlarged distributions, linear algebra gives
$Tq(A)\cap Tq(B)=Tq(A\cap B)$ whenever $\mathcal D^G\subset A\cap B$.
As $T\EE_N\subset TN$ and the restrictions of $q$ are submersions, applying this identity to $T\EE_N+\mathcal D^G$ and $\D+\mathcal D^G$, or $\PP+\mathcal D^G$, proves \eqref{eq:reduced-equation-distributions}.

The additional $k'$-contact and polarisation hypothesis makes the quotient a polarised PDE system; it is not implied by projectability alone. If $\mathcal D^G|_S\subset TS$, then $\mathcal D^G\subset TS\subset TN\cap\D$ along $S$. Thus
\[
 \D'|_{S'}=Tq(TN\cap\D)
 =Tq\big(TS\oplus(TN\cap\PP)\big),\qquad
 \PP'|_{S'}=Tq(TN\cap\PP).
\]
Since $TS\cap\PP=0$ and $\ker Tq=\mathcal D^G\subset TS$, the last sum descends directly:
$\D'|_{S'}=TS'\oplus\PP'|_{S'}$. Also $S'\subset\EE'$, proving the claim about solutions. Finally, the jet-type recognition theorem of \cite{JetSource} identifies $(N',\D',\PP')$ locally with the canonical polarised Cartan geometry of a finite jet bundle, carrying $\EE'$ to an equation submanifold.
\end{proof}

Taking $N=U$ gives the direct quotient $(\D,\EE,\PP)\mapsto(\D',\EE',\PP')$. Taking $N$ to be a Hamiltonian-zero or other compatible locus allows an invariant-jet reduction without requiring the whole quotient $U/G$ to be of jet type. Conversely, the projectability conditions \eqref{eq:projective-polarised-reduction} permit reduction distributions that do not preserve the Cartan distribution individually, as occurs with generalised symmetries. 

\subsection{Two compatible lambda-symmetries of a scalar ODE}
\label{subsec:two-lambda-example}
A pair of $\lambda$-prolonged vector fields \cite{MurielRomero2012} need not span an involutive, projectable distribution. The following elementary example shows how a compatible pair fits the geometric quotient criterion; it does not assert a reduction theorem for arbitrary pairs.

On $J^3(\R,\R)$ use $(x,u,p,a,b)=(x,u,u_x,u_{xx},u_{xxx})$, with $D=\partial_x+p\partial_u+a\partial_p+b\partial_a$ and $\PP=\spanop\{\partial_b\}$. The $\lambda$-prolongations of $X=\partial_u$ for $\lambda=1$ and $-1$ are
\[
Z_+=\partial_u+\partial_p+\partial_a+\partial_b,\qquad
Z_-=\partial_u-\partial_p+\partial_a-\partial_b.
\]
They are independent and commute. In addition,
$[Z_\pm,D]=\pm Z_\pm-\partial_b$ and $[Z_\pm,\partial_b]=0$.
Thus, $\mathcal K=\spanop\{Z_+,Z_-\}$ meets both conditions of \eqref{eq:projective-polarised-reduction}.

The common invariants $x$, $v=a-u$ and $w=b-p$ define a local quotient $\rho:J^3(\R,\R)\to J^1(\R,\R)$, with
\[
\rho^*(\dd v-w\,\dd x)
=(\dd a-b\,\dd x)-(\dd u-p\,\dd x).
\]
Consequently, $\T\rho(\D+\mathcal K)=\ker(\dd v-w\,\dd x)$ and $\T\rho(\PP+\mathcal K)=\spanop\{\partial_w\}$: the quotient carries the standard polarised contact geometry. The invariant equation $\EE=\{b-p=0\}$, i.e. $u'''-u'=0$, reduces to $\overline{\EE}=\{w=0\}$, or $v'=0$ with $v=u''-u$. This is a simultaneous reduction from order three to order one by two nonzero $\lambda$-prolongations. Here, the same orbit distribution is generated by the ordinary prolongations of the point symmetries $e^x\partial_u$ and $e^{-x}\partial_u$.

\subsection{Exponential and telescopic symmetries}
Consider the nonlinear ODE $u''=3uu'-u^3$.
Writing $p=u'$, $a=u''$ and $F=a-3up+u^3$,
the vector field $X=u\partial_u$ is a
$\lambda$-symmetry with $\lambda=u$. Indeed,
\[
 X^{[\lambda,2]}=u\partial_u+
 (p+u^2)\partial_p+(a+3up+u^3)\partial_a,
 \qquad X^{[\lambda,2]}(F)=F.
\]
Introduce the covering $w'=u$ on
$M=J^2(\mathbb R,\mathbb R)\times\mathbb R_w$.
The distributions
\[
 \D=\spanop\{\partial_x+u\partial_w+
 p\partial_u+a\partial_p,\partial_a\},\qquad
 \PP=\spanop\{\partial_a\}
\]
define a polarised three-contact manifold. In fact,
the identification $w'=u$, $w''=p$, $w'''=a$
identifies this geometry with the canonical
polarised Cartan geometry of $J^3(\mathbb R,\mathbb R)$. The exponential vector field
\[
 Y=e^w\bigl(\partial_w+u\partial_u+
 (p+u^2)\partial_p+
 (a+3up+u^3)\partial_a\bigr)
\]
is a polarised Cartan symmetry tangent to
$\{F=0\}$. It is the third prolongation of
$e^w\partial_w$ in the covering presentation.
The change of variables $v=e^{-w}$ gives
$v'''=-e^{-w}F$ and transforms $Y$ into
$-\partial_v$. Hence, the quotient by $Y$
is a transverse Reeb reduction of $J^3$
by translations in $v$. The quotient carries
the canonical polarised $2$-contact geometry
of $J^2$ for $y=v'$, and the reduced equation
is simply $y''=0$.

Reconstruction gives $v=A+Bx+Cx^2/2$ and
\[
 u=-\frac{B+Cx}{A+Bx+Cx^2/2},
\]
on intervals where the denominator is nonzero.
Thus, the nonlocal exponential symmetry becomes
an ordinary Reeb symmetry on a polarised
contact covering, and the reduction explicitly
integrates the original nonlinear equation.

Moreover, on $p\ne0$, the field
$T=pX^{[\lambda,2]}$ is a telescopic vector
field with associated parameter
$\widetilde\lambda=u-a/p$. It has the same
orbit distribution as $X^{[\lambda,2]}$ and
therefore gives the same reduction. This
also illustrates the geometric relationship
between telescopic and $\lambda$-symmetries
\cite{MurielRomero2012}.

\section{Reduction by Cartan symmetries on invariant solutions}
\label{subsec:general-cartan-orbit-reduction}

The reduction of a polarised $k$-contact PDE system need not be generated by prolongations of vector fields on a fibred manifold. Moreover, the symmetry Lie algebra need not be abelian. Extending the Hamiltonian-zero-locus construction for finite-order jets in \cite{JetSource}, we study reduction and reconstruction of invariant solutions for general polarised $k$-contact PDE systems.

Let $(M,\D,\PP;\EE)$ be a polarised $k$-contact PDE
system and let $G$ act locally by
symmetries preserving $\D$, $\PP$, and $\EE$.
Denote its orbit distribution by $\mathcal D^G$.
For a local $k$-contact form
$\bm\eta$ associated with $\mathcal{D}$, the Hamiltonian of an infinitesimal
generator of the Lie group action $X$ is $\bm h_X=-\iota_X\bm\eta$.
Their common zero locus is intrinsically given by
\[
 Z=\{p\in M:\mathcal D^G_p\subset\D_p\}.
\]
Indeed, it is independent of the chosen $\bm \eta$.

\begin{proposition} 
\label{prop:cartan-orbit-foliation}
Assume that $Z$ is a regular invariant submanifold,
that $\mathcal D^G|_Z$ has constant rank $d$, and that
$q:Z\to B=Z/G$ is a smooth local quotient.
Suppose that
\(
 \D_Z=TZ\cap\D, 
 \PP_Z=TZ\cap\PP
\)
have constant rank. Then,
\[
 \overline{\D}=Tq(\D_Z),\qquad
 \overline{\PP}=Tq(\PP_Z)
\]
are well-defined regular distributions, and
$\overline{\PP}$ is integrable and isotropic.
 Suppose additionally that
\(
 \mathcal D^G\cap\PP=0, 
 \D|_Z=\D_Z+\PP|_Z,
\)
and that $(B,\overline{\D},\overline{\PP})$
is a polarised $k'$-contact manifold.
If $\EE_Z=\EE\cap Z$ and
$\overline{\EE}=q(\EE_Z)$ are regular,
then there is a local correspondence between
$G$-invariant polarised Legendrian solutions of
$\EE$ and polarised Legendrian solutions of
$\overline{\EE}$. The latter have dimension $n-d$,
where $n=\rank(\D/\PP)$.
\end{proposition}

\begin{proof}
The action preserves $Z$, $\D$ and $\PP$.
Consequently, $\D_Z$ and $\PP_Z$ are invariant
and descend under the regular quotient.
Since $\PP_Z$ is involutive, its projection is
involutive and hence isotropic.

On $Z$ one has $\mathcal D^G\subset\D_Z$.
Thus the inverse image under $q$ of an integral
submanifold of $\overline{\D}$ is tangent to
$\D_Z$. If $\overline S\subset\overline{\EE}$
is a polarised Legendrian solution, its local
saturation $S=q^{-1}(\overline S)$ satisfies
\[
 \D_Z|_S=TS\oplus\PP_Z|_S.
\]
Indeed, the directness follows from
$\mathcal D^G\cap\PP=0$ and
$T\overline S\cap\overline{\PP}=0$.
The additional identity
$\D|_Z=\D_Z+\PP|_Z$ then gives
$\D|_S=TS\oplus\PP|_S$.
Hence $S$ is a polarised Legendrian solution.
The converse follows by projection.
\end{proof}

The proposition depends on the orbit foliation,
not on commutativity of the symmetry Lie algebra.
By Frobenius' theorem, $\mathcal D^G|_Z$ admits
local commuting generators
$Y_i=\partial/\partial s^i$, even when the
original fundamental fields $X_a$ do not commute.
Locally $Y_i=f_i^aX_a|_Z$, with an invertible
matrix $(f_i^a)$, so the Hamiltonian-zero
constraint is unchanged.

These commuting fields need not be Cartan
symmetries on the ambient manifold. Indeed,
\[
 [fX,V]=f[X,V]-V(f)X.
\]
Nevertheless, on $Z$ the correction term lies
in $\D_Z$, and the fields preserve $\D_Z$.
They also preserve $\PP_Z+\mathcal D^G$, which
is sufficient for the polarised quotient.
Thus,  the local rectification is a computational device, not an additional abelian symmetry hypothesis.

For canonical finite-jet geometries with
$r>1$, or $r=1$ and fibre dimension $m>1$,
preservation of the canonical polarisation
follows automatically from preservation of
the Cartan distribution \cite{JetSource}.
No point-prolongation assumption is required.

\section{Reconstruction of  reduced {\it k}-contact PDEs}\label{sec:reconstruction}

The existence of a reduced distribution does not guarantee that their solutions allow for a reconstruction of the initial ones. Let us now
formulate a local criterion in the case where the group
orbits are transverse to the initial Cartan distribution.

Assume
$\mathcal D\cap\mathcal D^G=0$. Then,
$Tq|_{\mathcal D}:\mathcal D\to\overline{\mathcal D}$
is a vector-bundle isomorphism over $q$, and the
original distribution defines a partial horizontal
lifting of the reduced one.

Let $\overline S\subset B$ be an immersed integral
submanifold of $\overline{\mathcal D}$, and define on
$q^{-1}(\overline S)$ the distribution
\(
 \mathcal H_{\overline S}
 =\mathcal D\cap T(q^{-1}(\overline S)).
\)
It has rank $\dim\overline S$ and projects
isomorphically onto $T\overline S$.

\begin{proposition}\label{prop:Levi-reconstruction}
Under the preceding hypotheses,
$\mathcal H_{\overline S}$ is involutive if and only if
\begin{equation}\label{eq:reconstruction-obstruction}
 \mathcal L_{\mathcal D}
 \bigl(\mathcal H_{\overline S},
       \mathcal H_{\overline S}\bigr)=0.
\end{equation}
If the above condition holds, then each point of
$q^{-1}(\overline S)$ is contained in a local integral
manifold $S$ of $\mathcal D$ so that
$q|_S:S\to\overline S$ is a local diffeomorphism
onto its image. On $J^r\pi$, if $\dim S=\dim Q$ and
$TS\cap  \mathcal{G}^r_\pi=0$, the lifted integral manifold
is locally the image of a holonomic section.
If, moreover, $\overline S\subset\overline{\mathcal E}$,
then this section solves the original invariant
equation $\mathcal E$.
\end{proposition}

\begin{proof}
As $\mathcal H_{\overline S}$ is tangent to
$q^{-1}(\overline S)$, the bracket of any two of its
local sections is tangent to this inverse image.
It belongs to $\mathcal H_{\overline S}$ precisely
when it also belongs to $\mathcal D$. By the definition
of the Levi tensor, this is equivalent to
\eqref{eq:reconstruction-obstruction}.

Frobenius' theorem ensures local integral
manifolds of $\mathcal H_{\overline S}$. Since
$Tq|_{\mathcal H_{\overline S}}$ is an isomorphism,
their projections are local diffeomorphisms onto
open subsets of $\overline S$.

In $J^r\pi$, the assumptions
$TS\subset\mathcal C^r_\pi$,
$\dim S=\dim Q$ and
$TS\cap\mathcal G^r_\pi=0$
give the standard holonomicity criterion. Finally,
the invariance and saturation of $\mathcal E$ imply
$q^{-1}(\overline{\mathcal E})=\mathcal E$ locally,
so the reconstructed holonomic section satisfies
the original equation.
\end{proof}

Condition
\eqref{eq:reconstruction-obstruction} is stronger
than the requirement that $\overline S$ be integral
for $\overline{\mathcal D}$. Indeed, the latter
only implies that the original Levi tensor takes
values in $\ker\beta$, namely in the normal
directions eliminated by the quotient. The
reconstruction criterion requires these remaining
components to vanish as well.

When $\mathcal D\cap\mathcal D^G\neq0$, horizontal lifting
is not unique. A reconstruction procedure 
requires additional geometric conditions.
This more general situation will
be considered separately.
\section{Reduction by regular Lie symmetries}
\label{sec:regular_lie_polarised_reduction}

Let us recover the classical Lie reduction to invariant solutions
within polarised $k$-contact geometry. This familiar case makes explicit
how Hamiltonian constraints, the Cartan distribution and its polarisation
behave under reduction.

Let $G$ act locally on $E$ by
$\pi$-projectable transformations. Assume that the orbit distributions induced by the action of $G$ on $E$ and $Q$
have the same constant rank $d$, where $0<d<n$, and that
\begin{equation}\label{eq:equal_orbit_ranks}
 T\pi(\mathcal D^G_E)=\mathcal D^G_Q,\qquad
 \rank\mathcal D^G_E=\rank\mathcal D^G_Q=d.
\end{equation}
Assume that $\bar E=E/G$ and $\bar Q=Q/G$ are manifolds.
Since $\mathcal D^G_E\cap\ker T\pi=0$, the map
$\pi\times q_E:E\to Q\times_{\bar Q}\bar E$ is a local
diffeomorphism, and $\bar\pi:\bar E\to\bar Q$ is a
fibred manifold. Let $\mathcal E\subset J^r\pi$ be a regular equation invariant under
the prolonged action, and write
$\mathcal C^r=\mathcal C^r_\pi$ and
$\mathcal P^r=\mathcal G^r_\pi=\ker T\pi_{r,r-1}$.
For local generators $X_a$ of the orbit distribution,
let $Y_a=\operatorname{pr}^{(r)}X_a$.
The invariant-jet constraint is the intrinsic submanifold
\begin{equation}\label{eq:hamiltonian_constraint_locus}
 \mathcal Z_G^r
 =\{p:Y_a(p)\in\mathcal C^r_p\,\qquad \forall a\}.
\end{equation}
Let us stress the relation of this submanifold with the standard theory of characteristics and the related reduction theory \cite{Olver1993}. Note that every adapted coordinate system $(x^i,u^\alpha_I)$ in $U\subset J^r\pi$ induces a unique $\bm \eta^r_\pi$ on its domain. Since the $Y_1,\ldots,Y_d$ are Cartan symmetries, they are Hamiltonian vector fields on $U$ and their Hamiltonians are given by the characteristics of these vector fields and their derivatives. Then, every $Y_1,\ldots,Y_d$ is tangent to $\mathcal{C}^r_\pi$ exactly when these functions vanish. This is a standard reduction for  PDEs \cite{Olver1993}. 

\begin{theorem} 
\label{thm:regular_invariant_jet_reduction}
Under the preceding hypotheses, $\mathcal Z_G^r$ is locally regular,
and the quotient is canonically identified with the reduced jet bundle
$ \mathcal Z_G^r\simeq Q\times_{\bar Q}J^r\bar\pi,
 \mathcal Z_G^r/G\simeq J^r\bar\pi.
$
If $q_r:\mathcal Z_G^r\to J^r\bar\pi$ is the quotient map,
the distributions
\begin{equation*}
 \mathcal C_Z=T\mathcal Z_G^r\cap\mathcal C^r,\quad
 \mathcal P_Z=T\mathcal Z_G^r\cap\mathcal P^r,\quad
 Tq_r(\mathcal C_Z)=\mathcal C^r_{\bar\pi},\quad
 Tq_r(\mathcal P_Z)=\mathcal G^r_{\bar\pi}
\end{equation*}
give the canonical polarised Cartan structure of the quotient, with 
corank $N^r_{\bar{\pi}}$.
\end{theorem}

\begin{proof}
The local identification of $E\simeq Q\times_{\bar Q}\bar E$ provides fibred coordinates
$(s^a,z^i,v^\alpha)$ so that $G$ acts along the $s$-variables leaving
$z^i,v^\alpha$ invariant. Choose $d$ infinitesimal generators
$X_a=\Xi_a^{\ b}(s,z)\partial_{s^b}$. The matrix $(\Xi_a^{\ b})$ is
invertible and their characteristics are
$Q_a^\alpha=-\Xi_a^{\ b}v^\alpha_{s^b}$.
By the finite-order characteristic identities of \cite{JetSource},
$\boldsymbol h_a=0$ is equivalent to
$D_IQ_a^\alpha=0$ for $|I|\le r-1$. Induction on $|I|$
then shows that $\mathcal Z_G^r$ is given precisely by
\(
 v^\alpha_{I+e_{s^b}}=0, |I|\le r-1.
\)
These independent coordinate constraints leave the $s$-variables
and the $z$-jets of $v$, proving regularity and the jet identification.
On this locus, the orbit directions are generated by
$\partial_{s^a}$, while the remaining Cartan generators are
$D_{z^i}$ and the  $z$-vertical derivatives of the highest-order.
Their projections span $\mathcal{C}^r_{\bar{\pi}}$, and the highest-order vertical generators generate $\mathcal G^r_{\bar\pi}$. This proves the remaining claims.
\end{proof}

\begin{example}
Consider the heat equation $u_t=u_{xx}$ on $t>0$ and
the Lie symmetry $X=2t\partial_t+x\partial_x$.
The action has orbit rank one on both the base
and the total space. Setting $s=\frac12\log t$,
$z=x/\sqrt t$ and $v=u$, we obtain $X=\partial_s$.
The invariant-jet locus $\mathcal Z_G^2\subset J^2\pi$
is determined by $2tu_t+xu_x=0$ and its first
total derivatives. By
Theorem~\ref{thm:regular_invariant_jet_reduction},
its quotient is canonically the polarised two-contact jet space $J^2(\mathbb R_z,\mathbb R_v)$. Invariant solutions have the form $u(t,x)=f(z)$.
Since $u_t=-zf'(z)/(2t)$ and $u_{xx}=f''(z)/t$,
the reduced equation is
\(
 f''+\frac z2f'=0.
\)
Thus, reduction on the Hamiltonian-zero locus
transforms the heat equation into an ordinary
differential equation, while preserving the
canonical polarised Cartan geometry.
\end{example}

\begin{corollary} 
\label{thm:regular_invariant_solution_correspondence}
Suppose that $\mathcal E_Z=\mathcal E\cap\mathcal Z_G^r$ and
$\overline{\mathcal E}=q_r(\mathcal E_Z)$ are regular.
There is a local bijection between $G$-invariant polarised
Legendrian solutions of $\mathcal E$ and polarised Legendrian
solutions of $\overline{\mathcal E}\subset J^r\bar\pi$.
The inverse map is saturation by the local $G$-orbits.
\end{corollary}

\begin{proof}
An invariant local section of $\pi$ is precisely the pullback
of a local section of $\bar\pi$ under the fibred identification
above. Their jets correspond through
$\mathcal Z_G^r\simeq Q\times_{\bar Q}J^r\bar\pi$;
the invariant equation restricts to the reduced equation.
Polarised Legendrian solutions of these jet models are
the corresponding holonomic section images.
\end{proof}

Thus, the Hamiltonian-zero construction recovers classical
invariant-solution reduction, and descends the equation, the
Cartan distribution, and its polarisation, without constructing a full system of higher-order differential invariants.

\section{Transverse Reeb reduction of non-invariant solutions}
\label{sec:transverse-reeb}

Let us consider a new reduction without imposing the $k$-contact Hamiltonian-zero constraints 
and action rank conditions in  Section~\ref{sec:regular_lie_polarised_reduction}. 

Let an abelian Lie group $G$ act regularly and freely on $E$ with orbit rank $d$, and suppose its prolongation preserves $\mathcal E\subset J^r\pi$. Assume that the matrix of generating characteristics $(Q_a^\alpha)$ has rank $d$ on the first-jet locus considered. Equivalently, the prolonged orbit distribution is transverse to $\mathcal C^1_\pi$. Thus, $d\le m$, and the tangent $n$-planes represented by these jets are transverse to the orbits in $E$. We can choose invariant independent variables $z^i$ with $\det(D_jz^i)\ne0$ and complete them to local fibred coordinates $(z^i,w^\alpha)$ rectifying the action. This point transformation, possibly of hodograph type, prolongs to a local equivalence of $r$-jet spaces preserving their Cartan distributions and canonical polarisations. In these coordinates,
\begin{equation}\label{eq:reeb_normal_form_action}
 X_a=\partial_{w^a},\qquad
 Y_a=\operatorname{pr}^{(r)}X_a=R_a^0=\partial_{w^a},
 \quad 1\le a\le d.
\end{equation}
As proved in \cite{JetSource}, the vector fields $R_a^0$
are some commuting Reeb fields of the adapted finite-jet
$k$-contact form for $J^r\pi$.

Let $q:J^r\pi\to B_r$, for $r\ge2$, be the local quotient by
these translations. The quotient has coordinates
\begin{equation}\label{eq:reeb_invariant_coordinates}
 z^i,\quad w_I^a\ (1\le |I|\le r,\ 1\le a\le d),\qquad
 w_I^\beta\ (|I|\le r,\ d<\beta\le m).
\end{equation}
The first group of surviving jet variables represents
jets of exact, hence closed, one-forms. More precisely,
locally one may identify
\begin{equation}\label{eq:reeb_closed_forms_jet_realisation}
 B_r\simeq
 \left\{(j^{r-1}\alpha^1,\ldots,j^{r-1}\alpha^d):
       j^{r-2}(d\alpha^a)=0,\ 1\le a\le d\right\}
 \times_Z J^r(Z,\mathbb R^{m-d}),
\end{equation}
where the first factor consists of formally closed
$(r-1)$-jets of one-forms and the identification uses
symmetry of the higher derivatives.

\begin{proposition}
\label{prop:transverse_reeb_reconstruction}
Under the preceding local hypotheses and for $r\ge2$, let $\overline{\bm\eta}$ be the tuple of basic forms on $B_r$ induced by the adapted $N^r_\pi$-contact coframe after deleting the $d$ components $\eta_0^a$. Set $\overline{\mathcal D}=Tq(\mathcal C^r_\pi)$, $\overline{\mathcal P}=Tq(\mathcal G^r_\pi)$, and $\overline{\mathcal E}=q(\mathcal E)$. Then $(B_r,\overline{\mathcal D},\overline{\mathcal P};\overline{\mathcal E})$ is a polarised $(N^r_\pi-d)$-contact PDE system, with $\overline{\mathcal D}=\ker\overline{\bm\eta}$. Every polarised Legendrian solution of $\overline{\mathcal E}$ projecting locally diffeomorphically to the chosen independent variables admits a local polarised Legendrian lift solving $\mathcal E$, unique up to the $\mathbb R^d$-action. Conversely, every original solution admitting this  presentation projects to such a reduced solution.
\end{proposition}

\begin{proof}
All the retained contact-form components are basic for the
translations in \eqref{eq:reeb_normal_form_action}. The
discarded components satisfy
\begin{equation}\label{eq:reeb_curvature_identity}
 \dd\eta_0^a=(-1)^{r-1}
 \sum_{|J|=r-1}\frac{z^J}{J!}\,\dd\eta_J^a,
 \qquad 1\le a\le d.
\end{equation}
The original adapted Reeb fields project giving a commuting Reeb frame
complementary to $\ker\overline{\boldsymbol\eta}$. For $r\ge2$, the
reduced mixed Levi pairing is the Spencer contraction, which has
trivial radical. The projected Reeb fields form a commuting transverse
frame. Hence, $\overline{\D}$ is $(N^r_\pi-d)$-contact. The projected
total derivatives and highest-order vertical fields provide an
integrable isotropic splitting.  To verify its maximal rank, observe
that for $r\ge2$ the mixed Levi bracket between a total derivative and
a highest-order vertical derivative takes values in the retained
contact components of order $r-1$. It is therefore still the Spencer
contraction.  If an isotropic subspace of $\overline{\mathcal D}$
projects onto an $\ell$-dimensional subspace of the horizontal
complement, the same symbol argument as in \cite{JetSource} gives
\[
 \dim L\le \ell+m\binom{n-\ell+r-1}{r}
 \le m\binom{n+r-1}{r}
 =\rank\overline{\mathcal P}.
\]
As $\overline{\PP}$ attains this bound, it is Legendrian of maximal
rank.

Finally, on the inverse image of a polarised Legendrian solution
$\overline S$, all retained contact forms and their differentials
vanish on its tangent directions.
Identity~\eqref{eq:reeb_curvature_identity} makes the remaining
equations $\eta_0^a=0$ a flat local $\mathbb R^d$-connection over
$\overline S$. They can therefore be integrated locally, uniquely up
to additive constants in the $w^a$. Equivalently, the reduced data
supply closed one-forms $\alpha^a=\sum_i w_i^a\,\dd z^i$ with local
potentials $w^a$. The retained contact equations ensure that all
higher jet coordinates agree with derivatives of these potentials. The
lift is holonomic and lies in $\mathcal E$ by invariance; projecting
an original solution gives the converse.
\end{proof}

The above construction
retains that solutions depend on $n$ variables. One obtains a $k$-contact PDE system whose polarised Legendrian submanifolds allow us to reconstruct the original solutions.

\subsection{Scaling the heat equation to the Burgers equation}
\label{subsec:heat-burgers}

Consider $u_t=u_{xx}$ on the positive-fibre bundle
$\pi:\mathbb R^2_{(t,x)}\times\mathbb R_{>0}\to
\mathbb R^2_{(t,x)}$. The Lie symmetry
$X=u\partial_u$ is vertical relative to $\pi$ and  illustrates why the present
construction differs from the base-orbit reduction
of Section~\ref{sec:regular_lie_polarised_reduction}.
Set $s=\log u$, so that its second prolongation
is $\partial_s$. In $J^2\pi$, introduce
\(
 A=s_x,  B=s_t,  C=s_{xx}, 
 D=s_{xt}\), and \(F=s_{tt}.
\)
The jet Cartan contact forms 
\[
 \theta_0=\dd s-A\,\dd x-B\,\dd t,\qquad
 \theta_x=\dd A-C\,\dd x-D\,\dd t,\qquad
 \theta_t=\dd B-D\,\dd x-F\,\dd t,
\]
give rise to $\bm \eta^2_\pi=(\theta_0-x\theta_x-t\theta_t,\theta_x,\theta_t)$.
Quotienting by $\partial_s$, one obtains a two-contact form $\bm\eta=(\bar\theta_x,\bar\theta_t)$ on a seven-dimensional quotient, with
polarisation
$\overline{\mathcal P}
 =\spanop\{\partial_C,\partial_D,\partial_F\}$.
Then, $(J^2\pi/\mathbb{R}_{>0},\ker \bm\eta,\overline{\mathcal{P}})$ is not a full first- or higher-order jet bundle:
its dimension, distribution corank, and polarisation rank do not
jointly match those of a standard finite-order jet model.

A polarised Legendrian solution of the quotient satisfies
$A_x=C$, $A_t=B_x=D$, and $B_t=F$.
Thus, $\alpha=A\,\dd x+B\,\dd t$ is closed. The heat
equation itself becomes $B=C+A^2$, and therefore
\(
 A_t=A_{xx}+2AA_x,
\)
the viscous Burgers equation in this normalisation.
Conversely, any local solution of this equation gives
$B=A_x+A^2$ and a closed one-form $\alpha$.
Locally $\alpha=\dd s$, and $u=e^s$ solves the original
heat equation, uniquely up to a positive multiplicative
constant. The example exhibits a reduction to a
non-jet polarised two-contact geometry without restricting
to invariant solutions.

\section{Conclusions and outlook}\label{sec:limits}

The intrinsic characterisation of finite-order jet bundles in \cite{JetSource} provides a starting point for a wider theory of PDEs on polarised $k$-contact manifolds. We have established sufficient conditions for iterated prolongations, extended symmetry reduction to quotients not necessarily of jet type, and obtained criteria for local reconstruction. In particular, the transverse Reeb reduction of the heat equation illustrates how a non-jet polarised $k$-contact geometry can describe reduced solutions. These results suggest further extensions of the approach of \cite{JetSource}, for instance to Cartan–Nurowski systems and Monge systems.


\end{document}